\documentclass{article}

\usepackage{amsmath}
\usepackage{amssymb}
\usepackage{amsthm}
\usepackage{graphicx}
\usepackage{xcolor}
\usepackage{bm}
\usepackage{booktabs}
\usepackage{caption}
\usepackage{enumitem}
\usepackage{placeins}
\usepackage{multirow}

\usepackage[ruled,linesnumbered]{algorithm2e}
\usepackage[a4paper,left=2.8cm,right=2.8cm,top=2.5cm,bottom=2.5cm]{geometry}
\usepackage{fancyhdr}

\usepackage{hyperref}
\definecolor{Mycolor}{RGB}{10,74,38}
\hypersetup{
  colorlinks=true,
  linkcolor=Mycolor,
  citecolor=Mycolor,
  urlcolor=Mycolor
}
\newtheorem{theorem}{Theorem}[section]
\newtheorem{corollary}[theorem]{Corollary}
\newtheorem{proposition}[theorem]{Proposition}
\newtheorem{lemma}[theorem]{Lemma}

\theoremstyle{definition}

\theoremstyle{remark}

\numberwithin{equation}{section}

\newcommand{\Sph}{\mathbb S^2}
\newcommand{\SO}{\mathrm{SO}(3)}

\newcommand{\BH}{\mathcal B(L^2)}
\newcommand{\HH}{\mathcal H}
\newcommand{\Pn}{\mathbb P_n}
\newcommand{\norm}[1]{\left\|#1\right\|}
\newcommand{\ip}[2]{\left\langle #1,#2\right\rangle}
\newcommand{\dd}{\,d}
\newcommand{\nnz}{\operatorname{nnz}}

\title{A compressed spherical-harmonic Galerkin method for boundary integral equations on 3D surfaces}

\author{ Hao-Ning Wu\footnotemark[1] \qquad Yuesheng Xu\footnotemark[2]
       }

\begin{document}

\maketitle
\footnotetext[1]{School of Mathematical Sciences and Fujian Key Laboratory of Mathematical Modeling and High Performance Scientific Computing, Xiamen University, Xiamen, Fujian, 361005, China (\texttt{hnwu@xmu.edu.cn})}
\footnotetext[2]{Department of Mathematics and Statistics, Old Dominion University, Norfolk, VA 23529, USA (\texttt{y1xu@odu.edu})}

\begin{abstract}
This paper develops a compressed spherical-harmonic Galerkin method for boundary integral equations arising from the interior Dirichlet problem for the Laplace equation on smooth star-shaped surfaces in $\mathbb{R}^3$. Discretizing the transformed integral equation on the unit sphere $\mathbb{S}^2$ via spherical-harmonic Galerkin yields a generally dense matrix requiring $\mathcal{O}(M^2)$ storage for $M=(n+1)^2$ unknowns up to degree $n$. For real-analytic radial parametrizations, target-centered geodesic polar coordinates resolve the directional weak singularity of the double-layer kernel, isolating an amplitude that extends real analytically across the resolved diagonal. Because simultaneous rotations on $SO(3)$ preserve the reference chord singularity, this analyticity yields uniform factorial bounds on the rotational derivatives of the double-layer operator. Combining $SO(3)$ character projections with Clebsch--Gordan selection rules then establishes exponential entrywise decay in the joint degree--order distance. Logarithmic-band truncation retains $\mathcal{O}(M\log^2 M)$ entries while preserving uniform Galerkin stability and any prescribed algebraic convergence order. Finally, pairing target-centered polar quadrature with logarithmic local azimuthal truncation and latitude-reused rotations assembles the compressed matrix in $\mathcal{O}(M^2\log^2 M)$ operations, versus $\mathcal{O}(M^3)$ for direct dense assembly. Numerical experiments confirm the exponential matrix decay and full-band accuracy.
\end{abstract}

\begin{quote}

\end{quote}

\section{Introduction}
 
This paper addresses the efficient numerical solution of boundary integral equations arising from three-dimensional elliptic boundary value problems, with the interior Dirichlet problem for the Laplace equation on smooth, star-shaped domains as a model equation. Representing the harmonic solution as a double-layer potential leads to a second-kind boundary integral equation for an unknown density; see, e.g., \cite{Atkinson1982,Kress1999,McLean2000,Mikhlin1957}. Once the density is determined, the solution can be recovered from the double-layer representation. Spherical-harmonic Galerkin methods for three-dimensional Laplace problems have a long history~\cite{Atkinson1982}. Subsequent work established stability and superalgebraic convergence of spectral collocation and fully discrete Galerkin methods on smooth
closed surfaces~\cite{GaneshGraham2004,GaneshGrahamSivaloganathan1998,GrahamSloan2002,Sloan1992}.

Using a smooth radial parametrization of the boundary surface, we pull back the integral equation to the unit sphere $\mathbb{S}^2\subset\mathbb{R}^3$. When applying the Galerkin method with spherical harmonics of degree at most $n$ to the spherical integral equation, the resulting linear system involves a dense $M\times M$ matrix, where $M=(n+1)^2$. As a consequence, storing the system and applying the discrete operator requires $\mathcal{O}(M^2) = \mathcal{O}(n^4)$ memory and computational work, creating a severe operational bottleneck. In this paper, we investigate how the surface geometry affects the decay of the spherical-harmonic Galerkin matrix, and how this decay can be used to reduce storage and computational cost while preserving accuracy. Wavelet Galerkin methods also provide compressed discretizations of surface integral equations; see, e.g., \cite{HarbrechtSchneider2006,LageSchwab1999}. Here we retain the global spherical-harmonic basis and derive exponential matrix localization from the analytic rotational regularity of the operator on real-analytic radial surfaces.

Numerical methods for logarithmic-kernel integral equations on curves have been studied in~\cite{AtkinsonSloan1991,KressSloan1993,SloanSpence1988Applications,SloanSpence1988Theory}. Our approach is motivated by the compressed Fourier--Galerkin method developed in \cite{CaiXu2008} for boundary integral equations on one-dimensional curves, as well as subsequent developments in related settings \cite{FangJiangSu2025, JiangWangXu2014, JiangXu2010, WangWangXu2010}. Extending this approach to two-dimensional surfaces requires accounting for a geometric difference. On curves, the kernel singularity factors into a singular but zonal kernel and a smooth geometric term, causing matrix entries off the main diagonal to decay rapidly. On surfaces, this separation breaks down because the physical distance generally depends on the unit tangent direction along which the source point approaches the target point, leaving a directional amplitude function that retains local surface geometry. We study how this amplitude changes under simultaneous rotations of the reference sphere. The representation theory of the rotation group $\mathrm{SO}(3)$ then connects this geometric dependence with the coupling between spherical harmonics. Our analysis proceeds as follows:
\begin{itemize}
\item \textbf{Resolution of the surface singularity.} We introduce target-centered geodesic polar coordinates $(\xi,v,\theta)$ to resolve the directional dependence
of the weakly singular kernel near the diagonal, where $\xi$ is the target point, $v$ is the unit tangent direction toward the source, and $\theta$ is their geodesic separation on $\mathbb S^2$. Factoring out the reference singularity yields a regular amplitude that extends smoothly to $\theta=0$ and is real analytic for real-analytic radial parametrizations.
\item \textbf{Analytic rotational regularity.} We study the double-layer operator under rotational conjugation on $\mathrm{SO}(3)$. Since simultaneous rotations preserve the reference singularity, rotational differentiation acts only on the regular amplitude near the diagonal. This allows us to establish uniform factorial bounds on the rotational derivatives of the operator.
\item \textbf{Joint degree--order localization.} Using character projections and the
Clebsch--Gordan selection rules for $\mathrm{SO}(3)$, we show that widely separated harmonic indices can interact only through high-degree rotational components. Analytic rotational regularity then gives exponential decay of the spherical-harmonic Galerkin matrix entries with respect to the joint degree--order distances of spherical harmonics.
\end{itemize}

Joint degree--order localization limits each row to $\mathcal O(b^2)$ retained entries for bandwidth $b\ge1$, whereas restricting only the degree difference generally retains $\mathcal O(nb)$ entries per row. For any prescribed algebraic convergence order, a sufficiently large logarithmic bandwidth preserves this order and Galerkin stability, with $\mathcal O(M\log^2 M)$ retained entries. We also develop target-centered polar quadrature and a band-restricted assembly procedure for the numerical realization of the compressed system.

The paper is organized as follows. Section~\ref{sec:scheme} presents the spherical-harmonic Galerkin method, its compressed formulation, and the associated perturbation estimates. The compression theorem is proved in Section~\ref{sec:proof}, based on the rotational regularity of
the double-layer kernel. Section~\ref{sec:numerical-realization} deals with numerical quadrature, band-restricted matrix assembly,
and computational costs. Numerical results are given in Section~\ref{sec:numerical}, followed by concluding remarks in Section~\ref{sec:conclusion}.

\section{Preliminaries on Boundary Integral Equations}\label{sec:bie}
Let $\Omega \subset \mathbb{R}^3$ be a bounded star-shaped domain with smooth boundary $\Gamma := \partial\Omega$, assumed to admit a smooth positive radial
parametrization over $\mathbb S^2$. We consider the interior Dirichlet boundary value problem for the Laplace equation in $\Omega$. Given continuous boundary data $g$, we seek a harmonic function $u$ satisfying
\begin{equation*}
\Delta u = 0 \quad \text{in } \Omega, \qquad u = g \quad \text{on } \Gamma.
\end{equation*}
Let 
\begin{equation}\label{eq:laplacekernel}
G(x,y) = \frac{1}{4\pi |x-y|}
\end{equation}
denote the fundamental solution of the Laplace equation in $\mathbb{R}^3$. We represent $u$ as a double-layer potential  in the form of
\begin{equation*}
u(x) = \int_\Gamma \partial_{n_y} G(x,y) \rho(y) \, dS_y, \qquad x \in \Omega
\end{equation*}
with an unknown boundary density $\rho$, where $n_y$ denotes the outward unit normal at $y \in \Gamma$. Taking the interior trace yields the second-kind boundary integral equation
\begin{equation}\label{eq:physical}
-\frac{1}{2}\rho(x) + \int_\Gamma \partial_{n_y} G(x,y) \rho(y) \, dS_y = g(x), \qquad x \in \Gamma
\end{equation}
for the density $\rho$. For these standard results on boundary integral equations, see \cite{Mikhlin1957}.

\subsection{Pullback to the unit sphere}
Let $\mathbb{S}^2 = \{\xi \in \mathbb{R}^3 : |\xi| = 1\}$ denote the unit sphere with surface measure $d\omega$. We parametrize the boundary surface $\Gamma$ via a smooth radial embedding $X: \mathbb{S}^2 \to \Gamma$ of the form $X(\xi) = r(\xi)\xi$, where $r \in C^\infty(\mathbb{S}^2)$ satisfies $r(\xi) \ge r_* > 0$. The associated area-weighted outward normal vector $N(\eta)$ and surface Jacobian $J(\eta)$ on $\Gamma$ are given by
$N(\eta) = r(\eta)^2\eta - r(\eta)\nabla_{\mathbb{S}^2}r(\eta)$ and $J(\eta) = |N(\eta)|$, respectively. The outward unit normal field satisfies $\nu(X(\eta)) = N(\eta)/J(\eta)$, and differential surface elements transform as $dS_{X(\eta)} = J(\eta) \, d\omega(\eta)$.

Pulling back the equation \eqref{eq:physical} to $\mathbb{S}^2$ via $\varphi:=\rho\circ X$ and $f:=g\circ X$ gives the operator equation
\begin{equation}\label{eq:operator-equation}
    A\varphi=f,\quad A:=a I+K,\quad a = -\frac12,
\end{equation}
where $I$ is the identity operator and $K$ is the pulled-back double-layer operator on
$L^2(\mathbb{S}^2)$ defined by
\begin{equation}\label{eq:layer-operators}
    (K\varphi)(\xi)
    =\int_{\mathbb{S}^2}
    k(\xi,\eta)\varphi(\eta)\,d\omega(\eta),
\end{equation}
with the kernel 
\begin{equation}\label{eq:layer-kernels}
    k(\xi,\eta)
    =\frac{(X(\xi)-X(\eta))\cdot N(\eta)}
    {4\pi|X(\xi)-X(\eta)|^3}.
\end{equation}
Let $L^2(\mathbb{S}^2)$ be the usual $L^2$ space, equipped with the standard inner product 
$\langle u,v\rangle:=\int_{\mathbb{S}^2}u\overline{v}\,d\omega$.
For a smooth boundary $\Gamma$, the operator $K$ is compact on $L^2(\mathbb{S}^2)$. Moreover, the classical theory of double-layer potentials ensures that $A=a I+K$ is boundedly invertible on $L^2(\mathbb{S}^2)$ for the interior Dirichlet problem; see, e.g., \cite{Mikhlin1957}.

\subsection{Structural differences between curves and surfaces}
\label{sec:structural-obstacle}

An important feature of boundary integral equations on smooth closed curves is that the singular part of the integral kernel can often be separated from a smooth remainder. Let $\Gamma\subset\mathbb R^2$ be a smooth closed curve with a regular, $2\pi$-periodic parametrization $\gamma(t)$. The normalized distance $\rho(t,s):={|\gamma(t)-\gamma(s)|}/{|2\sin((t-s)/2)|}$ extends smoothly across the diagonal $s=t$, with $\rho(t,t)=|\gamma'(t)|>0$. For the fundamental solution $G_2(x,y)=-\tfrac{1}{2\pi}\log|x-y|$ of the two-dimensional Laplace equation on the curve, its logarithmic singularity admits the decomposition
\[
G_2(\gamma(t),\gamma(s))=-\frac{1}{2\pi}\log\left|2\sin\frac{t-s}{2}\right|-\frac{1}{2\pi}\log\rho(t,s).
\]
The first term depends only on $t-s$ and is diagonal in the Fourier basis, while the second is a smooth kernel. Similarly, the double-layer kernel
\(
\tfrac{(\gamma(t)-\gamma(s))\cdot\nu(s)}{2\pi|\gamma(t)-\gamma(s)|^2}
\)
extends smoothly across the diagonal by second-order cancellation. These properties
facilitate Fourier--Galerkin matrix compression.

For a surface $\Gamma=X(\mathbb S^2)\subset\mathbb R^3$ parametrized by $X(\xi)=r(\xi)\xi$, however, the corresponding kernel generally depends on the direction of approach. Let $\eta=\cos\theta\,\xi+\sin\theta\,v$, where
$v\in T_\xi\mathbb S^2$ is a unit tangent vector. As $\theta\to0$, we have $|X(\xi)-X(\eta)|=|dX_\xi(v)|\,|\xi-\eta|+\mathcal{O}(|\xi-\eta|^2)$,
where $dX_\xi(v)$ denotes the differential of $X$ in the direction $v$ with
$|dX_\xi(v)|=\bigl(r(\xi)^2+|\nabla_{\mathbb S^2}r(\xi)\cdot v|^2\bigr)^{1/2}$.
The two-dimensional tangent space allows this leading factor to vary with the direction $v$. In particular, although the three-dimensional Laplace kernel \eqref{eq:laplacekernel} can be rewritten as
\[
G(X(\xi),X(\eta))=\frac{1}{4\pi|\xi-\eta|}\frac{|\xi-\eta|}{|X(\xi)-X(\eta)|},
\]
the second factor does not necessarily extend continuously across the diagonal in $(\xi,\eta)$. This motivates the use of the resolved variables $(\xi,v,\theta)$ in Section \ref{sec:proof}.

\section{Galerkin and Compressed Galerkin Methods}\label{sec:scheme}

We first recall the classical Galerkin discretization and its standard stability and approximation properties.  We then introduce a degree--order band truncation and isolate the perturbation estimates that connect matrix localization to the compressed scheme.

\subsection{Classical spherical harmonic Galerkin method}
\label{sec:classical-galerkin}

Let $\HH_\ell$ be the space of orthonormal complex spherical harmonics $\{Y_{\ell m}:-\ell\le m\le\ell\}$ of degree $\ell$; see details in \cite{MR0199449}.  Under the convention that the azimuthal dependence of $Y_{\ell m}$ is $e^{im\phi}$, we have
\begin{equation}\label{eq:z-rotation}
 U_{R_z(\alpha)}Y_{\ell m}
 =e^{-im\alpha}Y_{\ell m},
\end{equation}
where $(U_Rv)(\xi)=v(R^{-1}\xi)$; see, e.g.,
\cite[Sections~1.6.2 and~1.7]{DaiXu2013}. We define the space of spherical harmonics of degree at most $n$ by
\[\Pn=\bigoplus_{\ell=0}^n\HH_\ell,\]
and also the index set 
\(\Lambda_n=\{(\ell,m):0\le\ell\le n,\ -\ell\le m\le\ell\}\)
with $M=\dim\Pn=|\Lambda_n|=(n+1)^2$.
Let $P_n:L^2\to\Pn$ denote the orthogonal projection. For $t\ge0$, we
equip the Sobolev space $H^t(\Sph)$ with the norm
\begin{equation}\label{eq:sobolev}
 \norm{v}_{H^t}^2
 =\sum_{\ell=0}^\infty\sum_{m=-\ell}^{\ell}
 (1+\ell(\ell+1))^t
 |\langle v,Y_{\ell m}\rangle|^2.
\end{equation}
Consequently, for $v\in H^t(\Sph)$, we have
\(\norm{v-P_nv}_{L^2}
 \le C_t(n+1)^{-t}\norm{v}_{H^t},\)
where $C_t$ is independent of $n$ and $v$. We refer the reader to
\cite{AtkinsonHan2012,DaiXu2013,MR2274179} for these facts and estimates.

The spherical harmonic Galerkin matrix of the double-layer operator $K$ is given by
\[
 \mathbf K_n
 =[\ip{KY_{\ell'm'}}{Y_{\ell m}}]_{(\ell,m),(\ell',m')\in\Lambda_n}.
\]
The standard Galerkin approximation of \eqref{eq:operator-equation} seeks
$\varphi_n\in\Pn$ such that
\begin{equation*}
 a\ip{\varphi_n}{v}+\ip{K\varphi_n}{v}=\ip{f}{v}
 \qquad\text{for all }v\in\Pn.
\end{equation*}
Denoting by $\varphi_n=\sum_{(\ell,m)\in\Lambda_n}(\mathbf c_n)_{\ell m}Y_{\ell m}$ the numerical solution
gives the dense system
\begin{equation}\label{eq:galerkin-system}
 (a\mathbf I+\mathbf K_n)\mathbf c_n=\mathbf f_n, 
\end{equation}
where $(\mathbf f_n)_{\ell m}=\ip{f}{Y_{\ell m}}$ for $(\ell,m)\in\Lambda_n$.
Let $\BH$ denote the Banach space of bounded linear operators on $L^2(\Sph)$,
equipped with the operator norm. The following standard projection result for compact perturbations of the identity can be found in \cite{Atkinson1982,Atkinson1997,Kress1999}.

\begin{proposition}[Classical Galerkin stability and error]
\label{prop:classical-galerkin}
Suppose that $K$ is compact on $L^2(\Sph)$ and $A=aI+K$ is boundedly invertible. For all sufficiently large $n$, the Galerkin operator $A_n:=aI+P_nK|_{\Pn}$ is invertible, with 
\begin{equation}\label{eq:dense-uniform-stability}
 C_{\rm G}:=\sup_{n\ge n_0}\norm{A_n^{-1}}_{\Pn\to\Pn}<\infty.
\end{equation}
Moreover, the Galerkin solution $\varphi_n$ satisfies
\begin{equation}\label{eq:dense-galerkin-error}
 \norm{\varphi-\varphi_n}_{L^2}
 \le (1+C_{\rm G}\norm{K}_{\BH})
 \norm{\varphi-P_n\varphi}_{L^2}.
\end{equation}
\end{proposition}

\begin{proof}
We have $P_n v\to v$ in $L^2(\Sph)$ for all $v\in L^2(\Sph)$. By the compactness of $K$ and $K^*$, it follows that $\norm{K-P_nKP_n}_{\BH}\rightarrow 0$ as 
$n\rightarrow\infty$. Thus $B_n:=aI+P_nKP_n$ converges to $A$ in the operator norm. By the Neumann lemma, $B_n$ is uniformly invertible for all sufficiently large $n$. Since $B_n$ is block diagonal with respect to $L^2(\Sph)=\Pn\oplus\Pn^\perp$, with blocks $A_n$ and $aI$, the uniform invertibility of $A_n$ follows, proving \eqref{eq:dense-uniform-stability}. Projecting $A\varphi=f$ onto $\Pn$ and subtracting the Galerkin equation gives $A_n(P_n\varphi-\varphi_n) =P_nK(P_n\varphi-\varphi)$.
Consequently, we have $\norm{P_n\varphi-\varphi_n}_{L^2}\le C_{\rm G}\norm{K}_{\BH}
 \norm{\varphi-P_n\varphi}_{L^2}$.
The triangle inequality completes the proof of \eqref{eq:dense-galerkin-error}.
\end{proof}

\subsection{Compressed Galerkin method}\label{sec:compressed-galerkin}

The dense Galerkin matrix $\mathbf{K}_n$ has dimension $M \times M$ with $M= (n+1)^2$, requiring $M^2 = \mathcal{O}(n^4)$ entry evaluations and dense matrix storage. The objective of matrix compression is to eliminate weak, high-frequency interactions between distant harmonic modes while preserving the uniform stability and a prescribed algebraic convergence order of the uncompressed discretization.

\subsubsection{Joint degree--order truncation and compressed Galerkin scheme}
Spherical harmonics on two-dimensional surfaces are indexed by degree $\ell \in \{0,\dots,n\}$ and order $m \in \{-\ell,\dots,\ell\}$. For two harmonic mode indices $\lambda := (\ell,m)$ and $\mu := (\ell',m')$, we define the joint degree--order distance by
\begin{equation}\label{eq:frequency-distance}
    d(\lambda,\mu) := \max\{|\ell-\ell'|, |m-m'|\}.
\end{equation}
This distance measures separation in both degree and order. In particular, it distinguishes modes with the same degree but widely separated orders, which cannot be captured by the degree difference alone. Using the $\ell_1$- or $\ell_2$-distance on the index pairs changes only the constants in an exponential decay estimate. We use the $\ell_\infty$-distance because its bandwidth condition bounds the degree and order differences separately, giving a rectangular truncation pattern.

For a bandwidth integer $b \ge 0$, we define the band-truncated Galerkin matrix $\mathbf{K}_{n,b}$ by
\begin{equation}\label{eq:truncated-matrix}
    (\mathbf{K}_{n,b})_{\lambda\mu} := \begin{cases}
        (\mathbf{K}_n)_{\lambda\mu}, & d(\lambda,\mu) \le b, \\
        0, & d(\lambda,\mu) > b,
    \end{cases}
\end{equation}
and the compressed Galerkin scheme 
\begin{equation}\label{eq:truncated-system}
    (a\mathbf{I} + \mathbf{K}_{n,b})\mathbf{c}_{n,b} = \mathbf{f}_n.
\end{equation} 
When this system is invertible, its solution defines the approximate density
\[\varphi_{n,b} := \sum_{(\ell,m)\in\Lambda_n} (\mathbf{c}_{n,b})_{\ell m} Y_{\ell m} \in \mathcal{P}_n.\]
Let $K_{n,b}:\Pn\to\Pn$ denote the operator whose matrix in the spherical-harmonic basis is $\mathbf K_{n,b}$.

\subsubsection{Sparsity and perturbation analysis}
\begin{figure}[htbp]
  \centering
  \includegraphics[width=\textwidth]{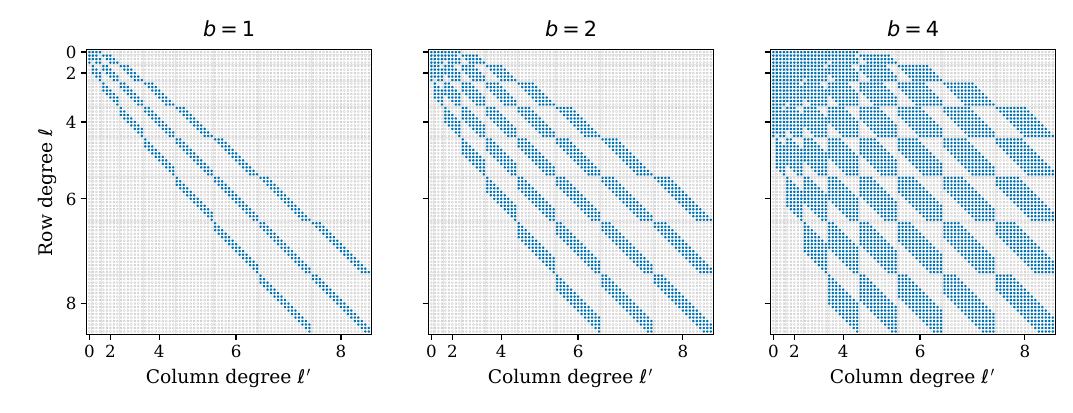}
  \caption{Degree--order compression masks for $n=8$ and $b=1,2,4$. Filled blue markers denote retained entries and grey markers denote discarded entries.}
  \label{fig:truncation-patterns}
\end{figure}

The truncation condition $d(\lambda,\mu) \le b$ restricts the retained entries for a target mode $\lambda = (\ell,m)$ to a 2D bounding box of size $(2b+1) \times (2b+1)$ in degree--order space. Consequently, each row of $a\mathbf{I} + \mathbf{K}_{n,b}$ contains at most $(2b+1)^2$ non-zero entries, yielding
\begin{equation}\label{equ:counting}
    \nnz(a\mathbf{I} + \mathbf{K}_{n,b}) \le M(2b+1)^2,
\end{equation}
where $\nnz(\cdot)$ denotes the number of non-zero entries of a matrix. Under exponential degree--order localization, a sufficiently large logarithmic bandwidth $b\asymp \log{n}$ preserves a prescribed algebraic convergence order of the Galerkin approximation while reducing the storage requirement from \(\mathcal O(n^4)\) for the dense Galerkin matrix to
\begin{equation*}
    \nnz(a\mathbf{I} + \mathbf{K}_{n,b}) = \mathcal{O}(M \log^2 M) = \mathcal{O}(n^2 \log^2 n).
\end{equation*}
Figure~\ref{fig:truncation-patterns} depicts the resulting joint bandwidth sparsity masks for $n=8$ and different $b$.

The following lemma identifies the bandwidth needed once exponential degree--order localization is established.

\begin{lemma}[Logarithmic bandwidth truncation error]\label{lem:logarithmic-truncation}
Suppose that the entries of the Galerkin matrix $\mathbf{K}_n$ decay exponentially with respect to the joint degree--order distance $d(\lambda,\mu)$; that is, there exist constants $C, c > 0$ independent of $n$ such that
\begin{equation}\label{eq:lemma-entry-decay}
    |(\mathbf{K}_n)_{\lambda\mu}| \le C e^{-c d(\lambda,\mu)} \qquad \text{for all } \lambda,\mu \in \Lambda_n \text{ and } n \ge 0.
\end{equation}
Then, for any prescribed target order $t > 0$, there exist constants $L_t, C_t > 0$ such that choosing the logarithmic bandwidth $b_n := \lceil L_t \log(n+2) \rceil$ guarantees the spectral norm error bound
\begin{equation}\label{eq:logarithmic-truncation}
    \|\mathbf{K}_n - \mathbf{K}_{n,b_n}\|_2 \le C_t (n+1)^{-t}.
\end{equation}
\end{lemma}

\begin{proof}
Let $\mathbf{E}_{n,b} := \mathbf{K}_n - \mathbf{K}_{n,b}$ denote the truncation error matrix. For a fixed row index $\lambda \in \Lambda_n$ and integer $h \ge 1$, the number of column indices $\mu \in \Lambda_n$ at exact distance $d(\lambda,\mu) = h$ is bounded by the perimeter of the 2D box in the $\ell_\infty$-metric in the sense of $(2h+1)^2 - (2h-1)^2 = 8h$. Using the entrywise decay bound \eqref{eq:lemma-entry-decay}, the row sums of the truncation error matrix satisfy
\begin{equation*}
    \sum_{\mu \in \Lambda_n} |(\mathbf{E}_{n,b})_{\lambda\mu}| 
    \le \sum_{h = b+1}^\infty 8h C e^{-ch} 
    = 8C e^{-c(b+1)} \frac{b(1 - e^{-c}) + 1}{(1 - e^{-c})^2} 
    \le C' (1+b) e^{-cb},
\end{equation*}
where $C' := 8C (1 - e^{-c})^{-2} > 0$ is independent of $n$ and $b$. By symmetry of the distance metric $d(\lambda,\mu)$, the identical bound holds for the column sums in the sense of
\begin{equation*}
   \sum_{\lambda \in \Lambda_n} |(\mathbf{E}_{n,b})_{\lambda\mu}| \le C' (1+b) e^{-cb}.
\end{equation*}
The matrix Schur test $\|\mathbf{E}_{n,b}\|_2 \le \sqrt{\|\mathbf{E}_{n,b}\|_1 \|\mathbf{E}_{n,b}\|_\infty}$ yields the spectral norm bound
\begin{equation}\label{eq:band-tail}
    \|\mathbf{K}_n - \mathbf{K}_{n,b}\|_2 \le C' (1+b) e^{-cb},
\end{equation}
uniformly in $n$.
Substituting $b = b_n = \lceil L_t \log(n+2) \rceil$ with $L_t \ge (t+1)/c$ into \eqref{eq:band-tail} yields
\begin{equation*}
    \|\mathbf{K}_n - \mathbf{K}_{n,b_n}\|_2 
    \le C' \bigl(1 + \lceil L_t \log(n+2) \rceil\bigr) (n+2)^{-c L_t} 
    \le C_t (n+1)^{-t},
\end{equation*}
where $C_t > 0$ is a constant independent of $n$. This completes the proof.
\end{proof}

\begin{proposition}[Stability and error of the compressed Galerkin scheme]
\label{prop:compressed-galerkin-stability}
Suppose that $K$ is compact on $L^2(\Sph)$ and
$A=aI+K$ is boundedly invertible. Let $b_n$ be a
sequence of bandwidths such that
$\delta_n:=\norm{\mathbf K_n-\mathbf K_{n,b_n}}_2
 \rightarrow 0$.
Then, for all sufficiently large $n$, the compressed
Galerkin operator $aI+K_{n,b_n}$ is invertible, with
\begin{equation}\label{eq:galerkin-stability}
 \norm{(aI+K_{n,b_n})^{-1}}_{\Pn\to\Pn}
 \le 2C_{\rm G},
\end{equation}
where $C_{\rm G}$ is given by \eqref{eq:dense-uniform-stability} and is independent of $n$. Moreover, the compressed Galerkin solution
$\varphi_{n,b_n}$ satisfies
\begin{equation}\label{eq:galerkin-error}
 \norm{\varphi-\varphi_{n,b_n}}_{L^2}
 \le 
 (1+2C_{\rm G}\norm{K}_{\BH})
 \norm{\varphi-P_n\varphi}_{L^2}
 +2C_{\rm G}\delta_n\norm{\varphi}_{L^2}.
\end{equation}
\end{proposition}

\begin{proof}
By Proposition~\ref{prop:classical-galerkin}, the dense Galerkin operators $A_n$ are uniformly invertible for sufficiently large $n$. Since the spherical-harmonic basis is orthonormal, we have
\(
 \norm{K_{n,b_n}-P_nK|_{\Pn}}_{\Pn\to\Pn} =\delta_n.
\)
For sufficiently large $n$, we have $C_{\rm G}\delta_n\le 1/2$. The Neumann lemma therefore gives \eqref{eq:galerkin-stability}. Let $e=P_n\varphi-\varphi_{n,b_n}$. Subtracting the compressed Galerkin equation from the projection of $A\varphi=f$ yields
\[
 (aI+K_{n,b_n})e
 =P_nK(P_n\varphi-\varphi)
 +(K_{n,b_n}-P_nK|_{\Pn})P_n\varphi.
\]
Hence $\norm{e}_{L^2} \le 2C_{\rm G}(\norm{K}_{\BH}\norm{\varphi-P_n\varphi}_{L^2}
 +\delta_n\norm{\varphi}_{L^2})$.
The triangle inequality yields \eqref{eq:galerkin-error}. 
\end{proof}

\section{Compression Theorem}\label{sec:proof}
Proposition~\ref{prop:compressed-galerkin-stability}
reduces the stability and convergence analysis of the
compressed Galerkin method to controlling the matrix
truncation error. By Lemma~\ref{lem:logarithmic-truncation},
it remains to establish exponential localization \eqref{eq:lemma-entry-decay} of
the double-layer Galerkin matrix in the joint
degree--order distance. 

\begin{theorem}[Compression theorem]\label{thm:main}
Suppose that $r$ is real analytic and that
$A=aI+K$ is boundedly invertible on $L^2(\Sph)$.  Then there exist constants
$C,c>0$, depending on $r$ but independent of $n$ and the harmonic indices,
such that the entries of the double-layer Galerkin matrix satisfy
\begin{equation}
 |\ip{KY_{\ell'm'}}{Y_{\ell m}}|
 \le Ce^{-c d((\ell,m),(\ell',m'))}.
 \label{eq:main-entry}
\end{equation}
Furthermore, for every $t>0$, there is $L_t>0$ such that, with
$b_n=\lceil L_t\log(n+2)\rceil$,
the following hold for all sufficiently large $n$:
\begin{enumerate}
\item \textbf{Near-linear sparsity.}  The retained system matrix satisfies
\begin{equation}\label{eq:main-nnz}
 \nnz(a\mathbf I+\mathbf K_{n,b_n})=\mathcal{O}(M\log^2M),
 \qquad M=(n+1)^2.
\end{equation}
\item \textbf{Optimal convergence and stability.}  The truncated system
\eqref{eq:truncated-system} is uniformly stable.  If
$\varphi=A^{-1}f\in H^t(\Sph)$, then
\begin{equation}\label{eq:main-error}
 \norm{\varphi-\varphi_{n,b_n}}_{L^2}
 \le C_t(n+1)^{-t}\norm{\varphi}_{H^t}.
\end{equation}
\end{enumerate}
\end{theorem}

\subsection{Geometric resolution and rotational regularity}\label{sec:geometry}

\begin{figure}[htbp]
\centering
\includegraphics[width=0.33\textwidth]{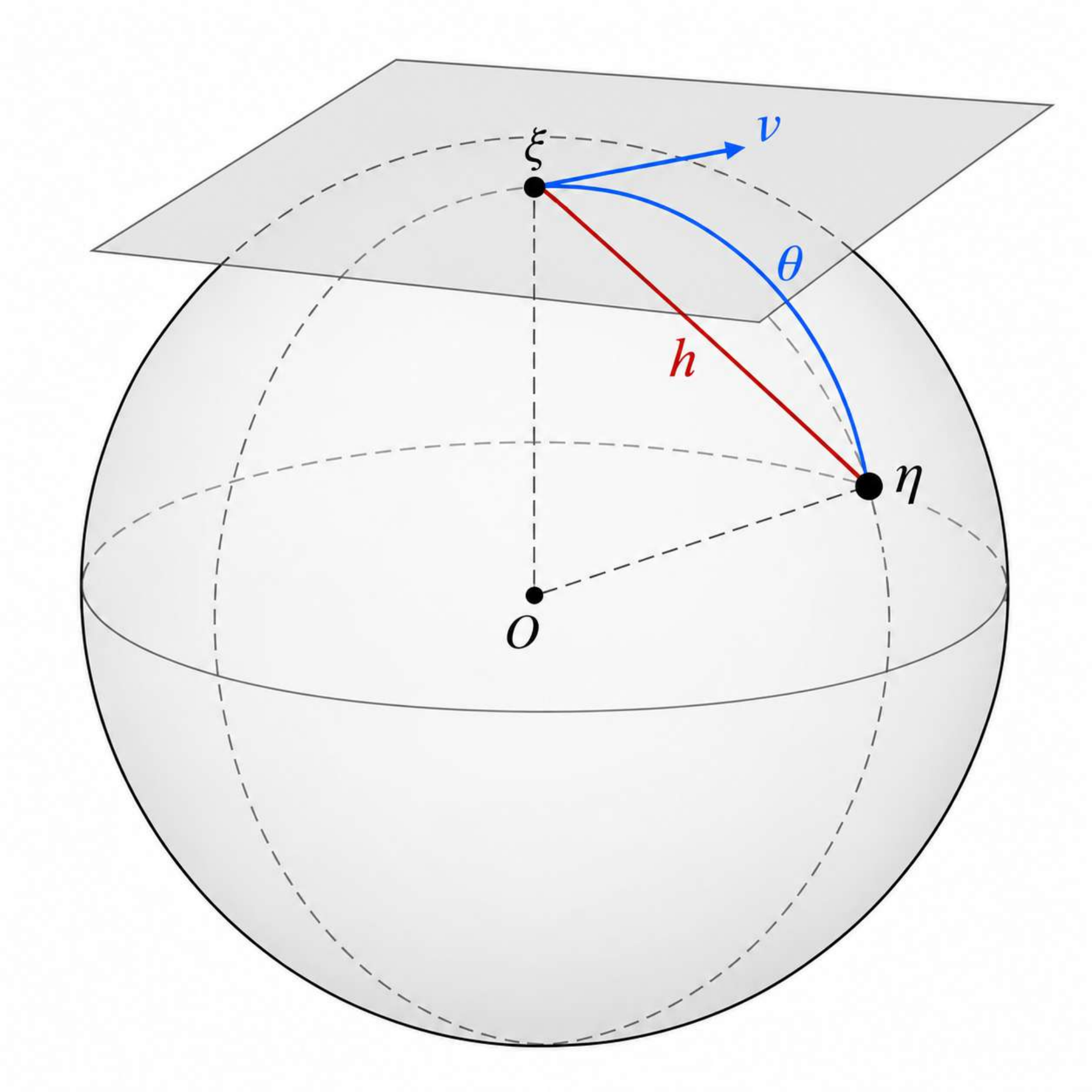}
\caption{Geodesic polar coordinates about the target $\xi$.}
\label{fig:geometry}
\end{figure}

The directional dependence identified in Section~\ref{sec:structural-obstacle} generally prevents
the double-layer kernel from having a smooth diagonal amplitude in the
variables $(\xi,\eta)$. We resolve this dependence by introducing geodesic
polar coordinates about the target.  We fix a target point $\xi\in\Sph$ and consider a source
point $\eta\in\Sph$, with their geodesic distance $\theta:=\arccos(\xi\cdot\eta)$ on the unit sphere satisfying
$\theta\in(0,\pi)$, as illustrated in Figure~\ref{fig:geometry}. The shorter great-circle arc from $\xi$ to $\eta$
has a unique initial unit tangent direction $v\in T_\xi\Sph$, given by
\[
v=\frac{\eta-(\xi\cdot\eta)\xi}{\sin\theta},
\qquad |v|=1.
\]
Indeed, this arc can be parametrized as $\gamma(t)=\cos t\,\xi+\sin t\,v$ 
for $0\le t\le\theta$, with $\gamma(0)=\xi$, $\gamma'(0)=v$, and $\eta=\gamma(\theta)
=\cos\theta\,\xi+\sin\theta\,v$.
The Euclidean distance between $\xi$ and $\eta$,
represented by the chord in Figure~\ref{fig:geometry},
is therefore
\begin{equation}\label{eq:h}
 h=|\xi-\eta|
 =2\sin(\theta/2)
 =\theta\,\frac{2\sin(\theta/2)}{\theta}.
\end{equation}
Thus, $(\xi,v,\theta)$ parametrizes source–target pairs near but off the diagonal, while the limiting variable \(v\) retains the direction of approach as $\theta\to0$.
The pair $(\xi,v)$ belongs to the compact unit tangent bundle $\mathcal U=\{(\xi,v)\in\Sph\times\Sph:\xi\cdot v=0\}$.

\begin{lemma}\label{lem:resolved}
Suppose that $r$  is real analytic. Then the functions
\begin{equation*}
 D(\xi,v,\theta)=\frac{X(\xi)-X(\eta)}h,
 \qquad
 E(\xi,v,\theta)=\frac{(X(\xi)-X(\eta))\cdot N(\eta)}{h^2}
\end{equation*}
extend real analytically to a neighborhood of
$\mathcal U\times[0,\theta_0]$ for any $\theta_0<\pi$. Moreover,
$|D|\ge r_*$.
\end{lemma}

\begin{proof}
Let $F(\theta)=X(\cos\theta\,\xi+\sin\theta\,v)$, where $F(0)=X(\xi)$, and
$Q(\theta)=(F(0)-F(\theta))\cdot N(\eta(\theta))$.
Both are real analytic in the resolved variables.
The numerator $F(0)-F(\theta)$ vanishes at $\theta=0$, while $Q(0)=0$ and $Q'(0)=-F'(0)\cdot N(\xi)=0$,
since $F'(0)=dX_\xi(v)$ is tangent to $\Gamma$ and $N(\xi)$ is normal.
Hence $(F(0)-F(\theta))/\theta$ and $Q(\theta)/\theta^2$ extend
jointly real analytically across $\theta=0$.
Since $2\sin(\theta/2)$ has a simple zero at $\theta=0$
and no other zeros on $[0,\theta_0]$, $D$ and $E$
admit the asserted real-analytic extensions. For fixed $\theta_0<\pi$, the compact set $\mathcal U\times[0,\theta_0]$ admits a finite cover by local analytic neighborhoods. Passing to smaller neighborhoods that still cover this set gives a positive uniform neighborhood size for the analytic extensions of $D$ and $E$. Finally, the radial parametrization yields the exact identity
\[
 |X(\xi)-X(\eta)|^2
 =r(\xi)r(\eta)|\xi-\eta|^2+[r(\xi)-r(\eta)]^2
 \ge r_*^2h^2.
\]
Therefore $|D(\xi,v,\theta)|\ge r_*$, and the same inequality persists at
$\theta=0$ by continuity.
\end{proof}

Substituting $E(\xi,v,\theta)$ and $|X(\xi)-X(\eta)|=h|D(\xi,v,\theta)|=h\sqrt{D(\xi,v,\theta)\cdot D(\xi,v,\theta)}$
into the kernel \eqref{eq:layer-kernels} of the pulled-back double-layer operator $K$  gives
\begin{equation}\label{eq:amplitudes}
 k(\xi,\eta)
 =\frac1h\frac{E}{4\pi(D\cdot D)^{3/2}}
 =h^{-1}a_K(\xi,v,\theta),
\end{equation}
where
\[
 a_K(\xi,v,\theta)
 :=\frac{E}{4\pi(D\cdot D)^{3/2}}.
\]
By Lemma~\ref{lem:resolved}, the amplitude $a_K$ is real analytic
in a neighborhood of the resolved diagonal. Thus, the singularity
of $k(\xi,\eta)$ is entirely captured by the factor $h^{-1}$.

\subsection{Rotational regularity and matrix localization}

Let $G:=\mathrm{SO}(3)=\{R\in\mathbb{R}^{3\times 3}: R^\top R=I,\ \det R=1\}$ be the group of rotations in $\mathbb{R}^3$. For $R\in G$, we define the unitary operator
$(U_Ru)(\xi):=u(R^{-1}\xi)$ on $L^2$ and the operator-valued orbit map $F_K(R):=U_RKU_R^{-1}$.
A change of variables in \eqref{eq:layer-operators} gives
\[
 (F_K(R)u)(\xi)
 =\int_{\Sph}k(R^{-1}\xi,R^{-1}\eta)u(\eta)\,d\omega(\eta).
\]
Thus $F_K(R)$ acts on the kernel by simultaneous rotation of the target and
source variables.  For $j=1,2,3$, let $R_j(\tau)$ be rotation through
angle $\tau$ about the $j$th coordinate axis, and let
$Z_j$ be the left-invariant vector field on $G$ defined by
\(
(Z_j\Psi)(R):=\left.\frac{d}{d\tau}
\Psi(RR_j(\tau))\right|_{\tau=0}.
\)
Thus, $Z_j$ differentiates functions on $G$ along
the one-parameter rotations generated by the $j$th
coordinate axis. With the coordinate axes orthonormal, the Laplace--Beltrami operator on $G$ is given by $-\Delta_G=-(Z_1^2+Z_2^2+Z_3^2)$. For $p\ge0$ and $F_K\in C^{2p}(G;\BH)$, let $M_p(K):=\sup_{R\in G}\norm{(-\Delta_G)^pF_K(R)}_{\BH}$.
In particular, the unitarity of $U_R$ gives
$M_0(K)=\norm{K}_{\BH}$.

For $j=1,2,3$, let
\[
 (\mathcal D_j g)(\xi,\eta)
 :=\left.\frac{d}{d\tau}
 g(R_j(\tau)\xi,R_j(\tau)\eta)\right|_{\tau=0}.
\]
The same notation denotes simultaneous rotation of $(\xi,v)$ in the
resolved variables, with $\theta$ fixed.

\begin{lemma}[Rotational derivatives]
\label{lem:uniform-rotation-estimates}
Suppose that $r$ is real analytic. There exist
constants $C,L>0$ such that, for every $q\ge0$ and all
$i_1,\ldots,i_q\in\{1,2,3\}$,
\begin{equation}\label{eq:rotation-kernel-bound}
 \left|
 \mathcal D_{i_1}\cdots\mathcal D_{i_q}k(\xi,\eta)
 \right|
 \le CL^q q!\,|\xi-\eta|^{-1},
 \qquad \xi\ne\eta.
\end{equation}
\end{lemma}

\begin{proof}
Fix $0<\theta_0<\pi$. By Lemma~\ref{lem:resolved} and $D\cdot D\ge r_*^2$, $a_K$ has a holomorphic extension bounded by $C_0$ in an $\varepsilon$-neighborhood of $\mathcal U\times[0,\theta_0]$. The neighborhood can be chosen so that $\operatorname{Re}(D\cdot D)>r_*^2/2$. Let $R_j(z)=\exp(zA_j)$ for complex $z$, where $\|A_j\|\le c_0$. Here the holomorphic extension is understood on the complexified resolved manifold, with the dot product extended complex bilinearly. Since $R_j(z)^\top R_j(z)=I$, the complex rotations preserve the constraints $\xi\cdot\xi=v\cdot v=1$ and $\xi\cdot v=0$, so all rotated pairs remain on this manifold. For $q\ge1$ and any $i_1,\ldots,i_q\in\{1,2,3\}$, let
\[
 P_\nu(z)=R_{i_\nu}(z_\nu)\cdots R_{i_1}(z_1),
 \qquad 1\le\nu\le q.
\]
The exponential bounds give
\[
 \|P_\nu(z)-I\|
 \le \exp\!\left(c_0\sum_{a=1}^{\nu}|z_a|\right)-1.
\]
We choose $\delta>0$ so that $\sqrt{2}(e^{c_0\delta}-1)<\varepsilon$. Since $|\xi|=|v|=1$, all points
$(P_\nu(z)\xi,P_\nu(z)v,\theta)$ remain in the same neighborhood
when $\sum_{a=1}^q|z_a|<\delta$, independently of $q$ and the rotation axes.
Thus $H(z_1,\ldots,z_q):=a_K(P_q(z)\xi,P_q(z)v,\theta)$
is analytic and bounded by $C_0$ whenever
$|z_a|<\delta/(2q)$. The holomorphic neighborhood and $\delta$ are independent of $q$; only the coordinate radii $\delta/(2q)$ of the Cauchy polydisc shrink as $q$ increases. Differentiating once in each variable at zero gives
\[
 \partial_{z_1}\cdots\partial_{z_q}H(0)
 =\mathcal D_{i_1}\cdots\mathcal D_{i_q}a_K(\xi,v,\theta).
\]
Cauchy's estimate in each variable, followed by $q^q\le e^q q!$, yields
\[
 |\mathcal D_{i_1}\cdots\mathcal D_{i_q}a_K|
 \le C_0\left(\frac{2q}{\delta}\right)^q
 \le C_0\left(\frac{2e}{\delta}\right)^q q!,
\]
uniformly on $\mathcal U\times[0,\theta_0]$; boundedness covers $q=0$.
Simultaneous real rotations preserve $h$, so \eqref{eq:amplitudes}
gives \eqref{eq:rotation-kernel-bound} for $\theta\le\theta_0$.
On the compact set $\theta\ge\theta_0$, the kernel $k$ is real analytic,
and the same argument gives $|\mathcal D_{i_1}\cdots\mathcal D_{i_q}k|
\le C_1L_1^q q!$. Since $h\le2$, this also implies
\eqref{eq:rotation-kernel-bound} after enlarging the constants.
\end{proof}

\begin{proposition}\label{prop:regularity}
Suppose that $r$  is real analytic. Then
$F_K\in C^\infty(G;\BH)$. Moreover, there exist constants $A_0,B_0>0$
such that
\begin{equation}\label{eq:factorial}
 M_p(K)\le A_0B_0^{2p}(2p)!,
 \qquad p=0,1,\ldots.
\end{equation}
\end{proposition}

\begin{proof}
For $R\in G$, let $k_R(\xi,\eta):=k(R^{-1}\xi,R^{-1}\eta)$.
If $(T_Rg)(\xi,\eta):=g(R^{-1}\xi,R^{-1}\eta)$, then
$(RR_j(\tau))^{-1}=R_j(-\tau)R^{-1}$ gives $Z_j(T_Rg)=-T_R(\mathcal D_jg)$.
Induction, without interchanging any rotation fields, therefore gives \[
 Z_{i_1}\cdots Z_{i_q}k_R(\xi,\eta)
 =(-1)^q
 (\mathcal D_{i_1}\cdots\mathcal D_{i_q}k)
 (R^{-1}\xi,R^{-1}\eta).
\]
By Lemma \ref{lem:uniform-rotation-estimates}, the estimate \eqref{eq:rotation-kernel-bound} holds uniformly for the corresponding derivatives of $k_R$. The singular factor is uniformly integrable in the sense of $\sup_{\xi\in\Sph}\int_{\Sph}
\frac{d\omega(\eta)}{|\xi-\eta|}=4\pi$,
and the same identity holds with $\xi$ and $\eta$
interchanged. The bounds \eqref{eq:rotation-kernel-bound} for derivatives of all orders, together with Taylor's formula and
Schur's test, justify differentiation under the integral in the operator norm. Consequently, $F_K\in C^\infty(G;\BH)$, and Schur's test yields
\begin{equation}\label{eq:orbit-derivative-bound}
\|Z_{i_1}\cdots Z_{i_q}F_K(R)\|_{\BH}
\le 4\pi CL^q q!,
\end{equation}
uniformly in $R\in G$. Since $-\Delta_G=-(Z_1^2+Z_2^2+Z_3^2)$, expanding $(-\Delta_G)^p$ gives $3^p$ ordered products of $2p$ rotation fields. Applying
\eqref{eq:orbit-derivative-bound} with $q=2p$ and taking the supremum over $R\in G$, we obtain
\[
M_p(K)
\le 4\pi C3^pL^{2p}(2p)!
\le A_0B_0^{2p}(2p)!, 
\]
where $A_0=4\pi C$ and $B_0=\sqrt{3}L$.
\end{proof}

Let $dR$ denote the normalized Haar measure on $G$, so that
$\int_G 1\,dR=1$. For each $j\ge0$, the space $\HH_j$ is invariant under
rotations, and $\pi_j(R):=U_R|_{\HH_j}$ defines an irreducible
representation of $G$ on $\HH_j$; see, e.g.,
\cite[Section~1.7]{DaiXu2013}. Let
$\chi_j(R):=\operatorname{tr}\pi_j(R)$ denote its character.  For $j\ge0$, define the degree-$j$ rotational component of $K$ by the
Bochner integral
\begin{equation}\label{eq:rotation-component}
 K_j=(2j+1)\int_G\chi_j(R)F_K(R)\,dR,
 \qquad j=0,1,\ldots.
\end{equation}
The following selection rules follow from the Clebsch--Gordan decomposition for $\mathrm{SO}(3)$
and the weights of rotations about the $z$-axis; see \cite[Chapter II, Sections 4--5]{BrockerTomDieck1985}. In particular, for fixed $\ell$ and $\ell'$,
the character projections recover the corresponding
spherical-harmonic matrix block, yielding the
reconstruction formula below.

\begin{lemma}[Clebsch--Gordan selection rule]\label{lem:selection}
For every $j\ge0$, $\ip{K_jY_{\ell'm'}}{Y_{\ell m}}=0$
unless $|\ell-\ell'|\le j\le\ell+\ell'$ and $|m-m'|\le j$.
Moreover, for all admissible indices $\ell,\ell',m,m'$,
\begin{equation}\label{equ:reconstruction}
 \ip{KY_{\ell'm'}}{Y_{\ell m}}
 =\sum_{j=|\ell-\ell'|}^{\ell+\ell'}
 \ip{K_jY_{\ell'm'}}{Y_{\ell m}}.
\end{equation}
\end{lemma}

\begin{proof} 
Consider fixed $\ell$ and $\ell'$. Under rotational conjugation, the matrix block between these harmonic degrees decomposes into components of degrees $j=|\ell-\ell'|,\ldots,\ell+\ell'$ by the Clebsch--Gordan rule. The character integral defining $K_j$ selects the degree-$j$ component. Summing these components recovers the original block and gives the reconstruction formula. Under rotations about the $z$-axis, the $(m,m')$ entry acquires the phase $e^{-\mathrm i(m-m')\alpha}$. Since a degree-$j$ component has only weights $-j,\ldots,j$, this entry vanishes when $|m-m'|>j$.
\end{proof}

By character orthogonality and the normalization of
the Haar measure, see, e.g.,
\cite{BrockerTomDieck1985}, we have 
\begin{equation}\label{eq:character-norm}
\int_G |\chi_j(R)|\,dR
\le
\left(\int_G|\chi_j(R)|^2\,dR\right)^{1/2}
=1.
\end{equation}
Moreover, the characters satisfy
$-\Delta_G\chi_j=j(j+1)\chi_j$.
These identities yield the following estimate for
the rotational components $K_j$.

\begin{lemma}\label{lem:component-decay}
For every $j\ge1$ and every integer $p\ge0$,
\begin{equation}\label{eq:component-decay}
 \norm{K_j}_{\BH}\le(2j+1)[j(j+1)]^{-p}M_p(K).
\end{equation}
\end{lemma}

\begin{proof}
For $j\ge1$, integration by parts on the compact group and
$(-\Delta_G)^p\chi_j=[j(j+1)]^p\chi_j$ give
\[
 K_j=(2j+1)[j(j+1)]^{-p}
 \int_G\chi_j(R)(-\Delta_G)^pF_K(R)\dd R.
\]
This Bochner identity follows by pairing with arbitrary elements of the dual
of $\BH$. Taking norms and using \eqref{eq:character-norm} proves
\eqref{eq:component-decay}.
\end{proof}

\begin{proposition}\label{prop:matrix-localization}
Suppose that $r$ is real analytic. Then there exist constants $C,c>0$ such that the Galerkin matrix entries satisfy
\begin{equation}\label{eq:analytic-entry}
 \left|\ip{KY_{\ell'm'}}{Y_{\ell m}}\right|
 \le Ce^{-c\,d(\lambda,\mu)}.
\end{equation}
The constants $C$ and $c$ depend only on the bounds in
\eqref{eq:factorial}, which in turn depend on the size of the complex neighborhood, the bounds for the analytic extensions, and the separation of $D\cdot D$ from zero.
\end{proposition}

\begin{proof}

By Proposition~\ref{prop:regularity}, the map $F_K$ is smooth and satisfies \eqref{eq:factorial}. Together with Lemma~\ref{lem:component-decay}, we obtain
\[
 \norm{K_j}_{\BH}
 \le A_0(2j+1)[j(j+1)]^{-p}B_0^{2p}(2p)!
 \le A_0(2j+1)\left(\frac{2B_0p}{j}\right)^{2p}
\]
for every $p\ge1$ and $j\ge1$, where $j(j+1)\ge j^2$ and $(2p)!\le(2p)^{2p}$.
For $j\ge8B_0$, let $p=\lfloor j/(4B_0)\rfloor$. Then $p\ge j/(8B_0)$ and $2B_0p/j\le1/2$, giving
\[
 \norm{K_j}_{\BH}
 \le A_0(2j+1)2^{-2p}
 \le A_0(2j+1)
 \exp\left(-\frac{\log2}{4B_0}j\right).
\] 
Enlarging $C$ to cover the finitely many indices $1\le j<8B_0$,
we obtain $\norm{K_j}_{\BH}\le Ce^{-cj}$ for all $j\ge1$.
When $d=d(\lambda,\mu)>0$, the reconstruction formula and both selection rules
in Lemma~\ref{lem:selection} give
\[
 \left|\ip{KY_{\ell'm'}}{Y_{\ell m}}\right|
 \le\sum_{j=d}^{\ell+\ell'}\norm{K_j}_{\BH}
 \le C\sum_{j\ge d}e^{-cj}
 \le C'e^{-cd}.
\]
For $d=0$, the result follows from
$|\ip{KY_{\ell'm'}}{Y_{\ell m}}|\le\norm{K}_{\BH}$ after enlarging the
constant.
\end{proof}

\subsection{Proof of the compression theorem}\label{sec:galerkin}

\begin{proof}[Proof of Theorem~\ref{thm:main}]
Proposition~\ref{prop:matrix-localization} gives estimate \eqref{eq:main-entry}. For $t>0$, choose
$b_n=\lceil L_t\log(n+2)\rceil$ as in Lemma~\ref{lem:logarithmic-truncation}, which gives
\eqref{eq:logarithmic-truncation}. Since $b_n=\mathcal O(\log M)$, the count \eqref{equ:counting} yields \eqref{eq:main-nnz}. The truncation error tends to zero, so Proposition~\ref{prop:compressed-galerkin-stability} gives uniform
stability for sufficiently large $n$. Substituting \eqref{eq:logarithmic-truncation} and the projection estimate
following \eqref{eq:sobolev} into \eqref{eq:galerkin-error} proves \eqref{eq:main-error}.
\end{proof} 

\section[Fully Discrete Compressed Galerkin Method]{Fully Discrete Compressed Galerkin Method}\label{sec:numerical-realization}

The preceding convergence analysis concerns compression of the exact Galerkin matrix. We now investigate its quadrature realization.

\subsection{Target-centered source transforms}\label{sec:implementation}
We first consider the source integral for a fixed target
$\xi\in\Sph$.  To resolve the weak singularity at $\eta=\xi$, we choose an
orthonormal basis $(e_1(\xi),e_2(\xi))$ of $T_\xi\Sph$ and introduce
geodesic polar coordinates $v(\phi;\xi)=\cos\phi\,e_1(\xi)+\sin\phi\,e_2(\xi)$
and $\eta(\theta,\phi;\xi)=\cos\theta\,\xi+\sin\theta\,v(\phi;\xi)$.
For the implementation, letting $\mathbf a$ be the Cartesian coordinate
vector least aligned with $\xi$, we consider $e_1(\xi)=\frac{\xi\times\mathbf a}{|\xi\times\mathbf a|}$
and $e_2(\xi)=\xi\times e_1(\xi)$.
Then $d\omega(\eta)=\sin\theta\,d\theta\,d\phi$ and $h=|\xi-\eta|=2\sin(\theta/2)$.
Since $\sin\theta=h\cos(\theta/2)$,
the singular factor $h^{-1}$ in \eqref{eq:amplitudes} is cancelled by
the surface element.  Thus the double-layer operator satisfies
\begin{equation}\label{eq:target-polar}
 (Ku)(\xi)=\int_0^{2\pi}\,\int_0^\pi a_K(\xi,v(\phi;\xi),\theta)\, u(\eta(\theta,\phi;\xi)) \cos(\theta/2) \,d\theta\,d\phi.
\end{equation}
The resolved amplitude is regular at $\theta=0$ by Lemma~\ref{lem:resolved}.
At $\theta=\pi$, $h=2$ and $X(\xi)-X(-\xi)=[r(\xi)+r(-\xi)]\xi\ne0$, so the amplitude is analytic there for real-analytic $r$. For spherical-harmonic inputs, the integrand therefore extends analytically through this endpoint and vanishes because $\cos(\theta/2)=0$.
Using $q$ Gauss--Legendre nodes $(\theta_r,\omega_r^\theta)$ on $[0,\pi]$
and $p$ equispaced nodes $\phi_j=2\pi j/p$, with $\omega^\phi=2\pi/p$, for a target $\xi_i$
we obtain a numerical approximation
\begin{equation}\label{eq:polar-quadrature}
 \mathcal Q_i^{K,q,p}[u]
 =\sum_{r=1}^q\sum_{j=0}^{p-1}
 \omega_r^\theta\omega^\phi\,
 a_K(\xi_i,v(\phi_j;\xi_i),\theta_r)\,
 u(\eta_{irj})\cos(\theta_r/2),
 \qquad \eta_{irj}=\eta(\theta_r,\phi_j;\xi_i),
\end{equation}
for $ (Ku)(\xi_i)$. To evaluate $\mathcal Q_i^{K,q,p}[Y_{\ell m}]$ for assembling Galerkin matrices, we express $Y_{\ell,m}$ in coordinates with pole $\xi_i$. Let
$R_i=(e_1(\xi_i),e_2(\xi_i),\xi_i)\in\SO$.
The change of basis
\begin{equation}\label{equ:DL}
Y_{\ell m}(R_i\zeta)=\sum_{k=-\ell}^{\ell}[D_\ell(R_i)]_{mk}Y_{\ell k}(\zeta)
\end{equation}
defines the unitary matrix $D_\ell(R_i)$.
With the local moments
$\widetilde\sigma_{\ell k}^{K,q,p}(\xi_i)
:=\mathcal Q_i^{K,q,p}[Y_{\ell k}\circ R_i^{-1}]$, linearity gives
\begin{equation}\label{equ:QY}
 \mathcal Q_i^{K,q,p}[Y_{\ell m}]
 =\sum_{k=-\ell}^{\ell}[D_\ell(R_i)]_{mk}
 \widetilde\sigma_{\ell k}^{K,q,p}(\xi_i).
\end{equation}
Since $Y_{\ell k}(\zeta)=N_{\ell k}P_\ell^{|k|}(\cos\theta)e^{\mathrm i k\phi}$,
where $P_\ell^{|k|}$ is the associated Legendre polynomial and $N_{\ell k}$ is the spherical-harmonic normalization constant, the azimuthal sum in \eqref{eq:polar-quadrature} can be computed by FFT.
Let $g_{ir}^K(\phi)=4\pi a_K(\xi_i,v(\phi;\xi_i),\theta_r)\cos(\theta_r/2)$.
A length-$p$ FFT computes
\begin{equation}\label{eq:azimuthal-source-fft}
 \widehat g_{ir,k}^{K,p}
 =\frac1p\sum_{j=0}^{p-1}g_{ir}^K(\phi_j)e^{\mathrm i k\phi_j}.
\end{equation}
The remaining polar sum gives the local moments:
\begin{equation}\label{eq:local-source-moments}
 \widetilde\sigma_{\ell k}^{K,q,p}(\xi_i)
 =\frac12 N_{\ell k}\sum_{r=1}^q
 \omega_r^\theta P_\ell^{|k|}(\cos\theta_r)\widehat g_{ir,k}^{K,p}.
\end{equation}
To speed up the computation, we may compute only the local moments $|k|\le\min\{s,\ell\}$, where $0\le s\le n$ and $p\ge2s+1$, and
approximate \eqref{equ:QY} by
\begin{equation}\label{eq:global-source-moments}
 \mathcal Q_i^{K,q,p;s}[Y_{\ell m}]
 :=\sum_{|k|\le\min\{s,\ell\}}
 [D_\ell(R_i)]_{mk}\widetilde\sigma_{\ell k}^{K,q,p}(\xi_i),
 \qquad |m|\le\ell\le n.
\end{equation}
This truncates the local order $k$ while computing every global order
$m$. For $s=n$, we have
$\mathcal Q_i^{K,q,p;n}[Y_{\ell m}]=\mathcal Q_i^{K,q,p}[Y_{\ell m}]$.
Changing the tangent frame amounts to shifting the local azimuth. With exact angular integration, the phase factors in the local moments and rotation matrix cancel, even after restricting the local orders to $|k|\le s$. Finite azimuthal sampling introduces a dependence on the phase origin through aliasing, which is controlled uniformly in the frame by the aliasing estimates used in the proof of Proposition~\ref{prop:polar-fft-work}.
Related rotations for singular
quadrature are discussed in \cite{GimbutasVeerapaneni2013}.

\subsection{Band-restricted assembly and Galerkin matrix generation cost}
\label{sec:band-streaming}

We employ $L\ge n+1$ Gauss--Legendre nodes in $z=\cos\vartheta$ and
$P_{\rm out}\ge2n+1$ equispaced azimuthal nodes on each latitude for
the outer rule $(\xi_i,w_i)_{i=1}^{Q_{\rm out}}$,
where $Q_{\rm out}=LP_{\rm out}$. This positive rule is exact through
degree $2n$. This exactness gives discrete orthogonality of the spherical-harmonic basis. Since the source transforms are generally nonpolynomial, the assembled entries remain quadrature approximations. Let $\mathcal I_n(b)
 :=\{(\lambda,\mu)\in\Lambda_n\times\Lambda_n:
 d(\lambda,\mu)\le b\}$.
Using the source values \eqref{eq:global-source-moments} in the outer
quadrature, we accumulate only the retained entries in assembling the Galerkin matrix
\begin{equation}\label{eq:streamed-entry}
 (\mathbf K_{n,b;s,p}^{\mathrm{quad}})_{\lambda\mu}
 =\begin{cases}
 \displaystyle\sum_{i=1}^{Q_{\rm out}}
 w_i\overline{Y_\lambda(\xi_i)}\mathcal Q_i^{K,q,p;s}[Y_\mu],
 &(\lambda,\mu)\in\mathcal I_n(b),\\
 0,&\text{otherwise}.
 \end{cases}
\end{equation}
The row count used in \eqref{equ:counting} gives
\begin{equation}\label{eq:band-cardinality}
 |\mathcal I_n(b)|\le M(2b+1)^2,
 \qquad M=(n+1)^2,
\end{equation}
so $b=\mathcal O(\log M)$ requires $\mathcal O(M\log^2M)$ retained storage. For comparison, let $\mathbf K_{n,b}^{\mathrm{quad}}$ be
\eqref{eq:streamed-entry} with the same polar and outer rules, $s=n$, and $p=p_0\ge2n+1$.

Targets on the same outer latitude share the same polar rotation
$d_\ell(\vartheta):=D_\ell(R_2(\vartheta))$,
where $R_2(\vartheta)$ rotates through angle $\vartheta$ about the
$y$-axis and $D_\ell$ is as in \eqref{equ:DL}.
We compute its columns $|k|\le\min\{s,\ell\}$ once per latitude
and reuse them at all targets; the remaining rotations about the
$z$-axis require only diagonal phase factors.

\begin{proposition}[Complexity of band-restricted assembly]
\label{prop:polar-fft-work}
Suppose that $r$ is real analytic. Let the quadrature parameters $q,L,P_{\rm out}=\mathcal O(n)$ and bandwidth $b=\mathcal O(\log M)$. For any $t>0$, there are $s,p=\mathcal O(\log M)$ such that the compressed matrix \eqref{eq:streamed-entry} approximates
$\mathbf K_{n,b}^{\mathrm{quad}}$ with spectral-norm error $\mathcal O(n^{-t})$. Its assembly requires $\mathcal O(M^2\log^2M)$ operations.
\end{proposition}

\begin{proof}
We fix $0\le s\le n$ and $p\ge2s+1$. Let $g_{\xi,\theta}(\phi)=4\pi a_K(\xi,v(\phi;\xi),\theta)\cos(\theta/2)$, which is analytic in $\phi$ by
 Lemma~\ref{lem:resolved} near $\theta=0$ and \eqref{eq:amplitudes} elsewhere. Together with the bound $D\cdot D\ge r_*^2$, we have $|\widehat g_k|\le Ce^{-c|k|}$ uniformly in the target, polar angle, and tangent frame. The aliasing identity $\widehat g_k^{(p)}=\sum_{j\in\mathbb Z}\widehat g_{k+jp}$ implies
$|\widehat g_k^{(p)}-\widehat g_k|\le Ce^{-c(p-|k|)}$ for $|k|\le s$ and 
$|\widehat g_k^{(p_0)}|\le Ce^{-c|k|}$ for $|k|\le n$. The addition theorem gives
$|N_{\ell k}P_\ell^{|k|}(\cos\theta)|\le\sqrt{(2\ell+1)/(4\pi)}$. Together with \eqref{eq:local-source-moments} and $\sum_r\omega_r^\theta=\pi$,
we have
\[
 \sum_{k=-\ell}^{\ell}
 |\widetilde\sigma_{\ell k}^{K,q,p_0}
 -\mathbf1_{\{|k|\le s\}}\widetilde\sigma_{\ell k}^{K,q,p}|^2
 \le C(2\ell+1)(e^{-2cs}+e^{-2c(p-s)}),
\]
where the $p_0$ aliasing error is absorbed using $p_0-s\ge s+1$.
Summing over $\ell$ and using unitarity of the rotations yields
\begin{equation}\label{eq:local-angular-source-error}
 \sup_{\xi\in\Sph}\left(\sum_{\mu\in\Lambda_n}
 |\mathcal Q_{\xi}^{K,q,p_0}[Y_\mu]-\mathcal Q_{\xi}^{K,q,p;s}[Y_\mu]|^2\right)^{1/2}
 \le C(n+1)(e^{-cs}+e^{-c(p-s)}).
\end{equation}
Let $\mathbf E$ be the matrix with entries $(\mathbf E)_{i\mu}
 :=\mathcal Q_i^{K,q,p_0}[Y_\mu]
   -\mathcal Q_i^{K,q,p;s}[Y_\mu]$, where $1\le i\le Q_{\rm out}$ and $\mu\in\Lambda_n$, and let
$\mathbf Y_{i\lambda}=Y_\lambda(\xi_i)$ and $\mathbf W=\operatorname{diag}(w_i)$.
Outer exactness gives $\mathbf Y^*\mathbf W\mathbf Y=\mathbf I$ and
$\sum_iw_i=4\pi$, hence
\[
 \|\mathbf Y^*\mathbf W\mathbf E\|_{\mathrm F}
 \le\|\mathbf W^{1/2}\mathbf E\|_{\mathrm F}
 \le C(n+1)(e^{-cs}+e^{-c(p-s)}).
\]
Deleting entries cannot increase the Frobenius norm, which bounds the
spectral norm. Consequently,
\begin{equation}\label{eq:local-angular-matrix-error}
 \|\mathbf K_{n,b}^{\mathrm{quad}}
 -\mathbf K_{n,b;s,p}^{\mathrm{quad}}\|_2
 \le C(n+1)(e^{-cs}+e^{-c(p-s)} ),
\end{equation}
with constants $C,c>0$ depending only on the surface.

Kernel evaluation and the FFT--Legendre transforms require $\mathcal O(n^3p\log(p+1)+n^4(s+1))$ operations over all targets.
By conjugacy to rotations about the $z$-axis, $d_\ell(\vartheta)
=V_\ell\operatorname{diag}(e^{-\mathrm i k\vartheta})_{k=-\ell}^{\ell}V_\ell^*$.
The matrices $V_\ell$ can be precomputed in $\mathcal O(n^3)$
operations using recurrences for Wigner rotation matrices at $\pi/2$;
see \cite[Secs.~3 and~5]{Risbo1996}. Forming a partial block costs
$\mathcal O((\ell+1)^2(s+1))$, while its application at each
target costs $\mathcal O((\ell+1)(s+1))$.
Summing over the degrees and targets gives
$\mathcal O(n^4(s+1))$ operations, including outer harmonic
evaluation. The retained-entry updates require
$\mathcal O(Q_{\rm out}|\mathcal I_n(b)|)$ operations.
Using \eqref{eq:band-cardinality}, the total cost is
\begin{equation}\label{eq:assembly-cost}
 \mathcal O\!\left(M^2(s+1)+M^{3/2}p\log(p+1)
 +M^2(2b+1)^2\right).
\end{equation}
Finally, taking $s=\lceil L_t\log(n+2)\rceil$ with $cL_t>t+1$
and $p=2s+1$, for large $n$, we have
$\mathcal O(n^{-t})$ error in \eqref{eq:local-angular-matrix-error}, 
$\mathcal O(M^2\log M)$ source-transform cost, and the asserted
$\mathcal O(M^2\log^2M)$ assembly cost.
\end{proof}

\begin{corollary}[Stability and error of the fully discrete compressed Galerkin scheme]
\label{cor:fully-discrete}
Let $\varphi=A^{-1}f\in H^t(\Sph)$ for some $t>0$, and suppose that
the assumptions of Theorem~\ref{thm:main} hold. For this $t$, choose
the bandwidth $b=b_n$ as in that theorem and the local angular
parameters $s,p$ as in Proposition~\ref{prop:polar-fft-work}.
Suppose that the numerical quadrature used to compute
the band-restricted matrix and the right-hand side
has accuracy of order $\mathcal O((n+1)^{-\tau})$
for some $\tau>0$, measured in the matrix spectral
norm and the Euclidean norm, respectively. Then, for all sufficiently large $n$, the system
\(
 (a\mathbf I+\mathbf K_{n,b;s,p}^{\mathrm{quad}})
 \mathbf c_n^{\mathrm{quad}}=\mathbf f_n^{\mathrm{quad}}
\)
has a unique solution, and the inverse of its coefficient matrix has norm at most $2C_{\rm G}$. The corresponding density
$\varphi_n^{\mathrm{quad}}=\sum_{\lambda\in\Lambda_n}(\mathbf c_n^{\mathrm{quad}})_\lambda Y_\lambda$ satisfies
\begin{equation}\label{eq:fully-discrete-rate}
 \norm{\varphi-\varphi_n^{\mathrm{quad}}}_{L^2}
 =\mathcal O((n+1)^{-\min\{t,\tau\}}).
\end{equation}
\end{corollary}
\begin{proof}
By Lemma~\ref{lem:logarithmic-truncation} and \eqref{eq:local-angular-matrix-error}, the matrix compression and local angular truncation errors are each $\mathcal O((n+1)^{-t})$.
The triangle inequality and the assumed quadrature accuracy then give
$\|\mathbf K_n-\mathbf K_{n,b;s,p}^{\mathrm{quad}}\|_2=\mathcal O((n+1)^{-\min\{t,\tau\}})$.
The perturbation argument of Proposition~\ref{prop:compressed-galerkin-stability} therefore yields the inverse bound and the error estimate, with the additional right-hand side error bounded by $2C_{\rm G}\norm{\mathbf f_n-\mathbf f_n^{\mathrm{quad}}}_2$.
\end{proof}

When $r$ and $f$ are real analytic, the assumed quadrature accuracy $\mathcal{O}((n+1)^{-\tau})$ holds for any prescribed $\tau > 0$. Indeed, in the target-centered representation \eqref{eq:target-polar}, the surface Jacobian $\sin\theta = h\cos(\theta/2)$ cancels the weak singularity $h^{-1}$, so that by  Lemma~\ref{lem:resolved} the inner integrand is real analytic on $[0,\pi]\times[0,2\pi]$ and $2\pi$-periodic in $\phi$. Consequently, for spherical-harmonic modes of degree at most $n$, sufficiently resolved Gauss--Legendre and periodic trapezoidal rules with $q, p_0 = \mathcal{O}(n)$ converge exponentially in $n$, while the outer rule integrates products of spherical harmonics up to degree $2n$ exactly (cf. \cite{GrahamSloan2002}).

\section{Numerical Experiments}\label{sec:numerical}
We test the method on three real-analytic radial surfaces, $X_{\rm quad}(\xi)=1.8r_{\rm quad}(\xi)\xi$, $X_{\rm mix}(\xi)=1.8r_{\rm mix}(\xi)\xi$, and $X_{\rm multi}(\xi)=1.45r_{\rm multi}(\xi)\xi$, where $\xi=(x,y,z)\in\Sph$. Their radial functions are given by
\begin{align*}
 r_{\rm quad}(\xi)&=0.985+0.075x^2-0.075y^2+0.09xy+0.045z^2,\\
 r_{\rm mix}(\xi)&=1+0.18xy+0.15z^3-0.09z,\\
 r_{\rm multi}(\xi)&=1+0.25z+0.15(x^2-y^2)+0.10(x^3-3xy^2)
   +0.20xyz(x^2-y^2),
\end{align*}
respectively. The bounds $0.85\le r_{\rm quad},r_{\rm mix}\le1.15$ and $0.45\le r_{\rm multi}\le1.55$ ensure positivity.

\subsection{Manufactured density and convergence}
Given $\rho=0.8$ and  $d=(1,2,3)/\sqrt{14}$, we prescribe the analytic density
\begin{equation}\label{eq:manufactured-density}
 \varphi_*(\xi)=(1-2\rho\,d\cdot\xi+\rho^2)^{-1/2},
\end{equation}
and let $f=(aI+K)\varphi_*$ with $a=-\tfrac12$ on each surface. The Legendre generating function and the addition theorem give the exact spherical-harmonic expansion of the prescribed density $\varphi_*$ with coefficients
\[
 c^*_{\ell m}=\frac{4\pi\rho^\ell}{2\ell+1}\overline{Y_{\ell m}(d)}.
\]
Thus the density error is evaluated by
\begin{equation}\label{eq:manufactured-error}
 E_{L^2}(n,b)^2
 =\sum_{\ell=0}^n\sum_{m=-\ell}^{\ell}
 |c^*_{\ell m}-(\mathbf c_{n,b}^{\mathrm{quad}})_{\ell m}|^2
 +4\pi\sum_{\ell=n+1}^{\infty}\frac{\rho^{2\ell}}{2\ell+1}.
\end{equation}
The positive tail series includes all unresolved degrees. We evaluate the error \eqref{eq:manufactured-error} by direct summation through $\ell=2000$. For $\rho=0.8$, the omitted remainder satisfies
\[
 4\pi\sum_{\ell=2001}^{\infty}\frac{\rho^{2\ell}}{2\ell+1}
 \le \frac{4\pi\rho^{4002}}{4003(1-\rho^2)}<10^{-389}.
\]
The right-hand side is computed independently of the assembled matrices.
We integrate $K\varphi_*$ directly in target-centered polar coordinates,
using $K1=-\tfrac12$ to write 
\[
 f(\xi)=-\varphi_*(\xi)+\int_{\Sph} k(\xi,\eta)
 [\varphi_*(\eta)-\varphi_*(\xi)]\,d\omega(\eta).
\]
The coefficients of $a\varphi_*$ are inserted analytically, and only
$K\varphi_*$ is projected by quadrature.
Refining the source rule from $128\times320$ to $160\times384$ nodes and the outer rule from $160\times320$ to $192\times384$ nodes changes the right-hand-side coefficient vectors through degree $128$ by at most $1.33\times10^{-14}$ in Euclidean norm. We use the refined coefficients for all tested degrees.

\begin{figure}[htbp]
\centering
\includegraphics[width=\textwidth]{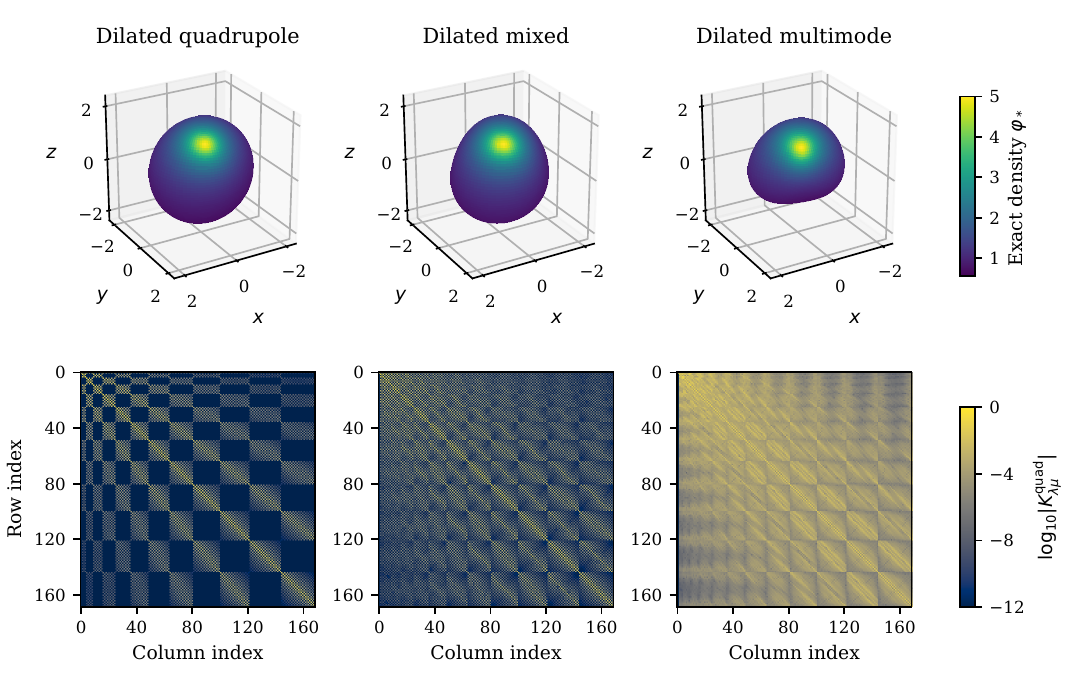}
\caption{Top: The three surfaces colored by the exact density \eqref{eq:manufactured-density}. Bottom: Entry magnitudes of their degree-$12$ quadrature Galerkin matrices.}
\label{fig:manufactured-geometry}
\end{figure}

For matrix generation, we take $q=n+24$ polar nodes and an outer
$(n+16)\times2(n+16)$ Gauss--Legendre--azimuthal grid.
On the quadrupole and mixed surfaces, we set $s=\min\{n,24\}$
and $p=\max\{64,4s\}$. On the multimode surface, we set
$s=\min\{n,48\}$ and round $\max\{128,10s/3\}$ up to a multiple of $8$ for $p$.
For $n\ge48$, these give $(s,p)=(24,96)$ and $(48,160)$, respectively.
Full-band and compressed systems use identical quadrature and local angular parameters.
Figure~\ref{fig:manufactured-geometry} shows the surfaces colored by the exact density
and the degree-$12$ Galerkin matrix magnitudes.

\begin{figure}[htbp]
\centering
\includegraphics[width=\textwidth]{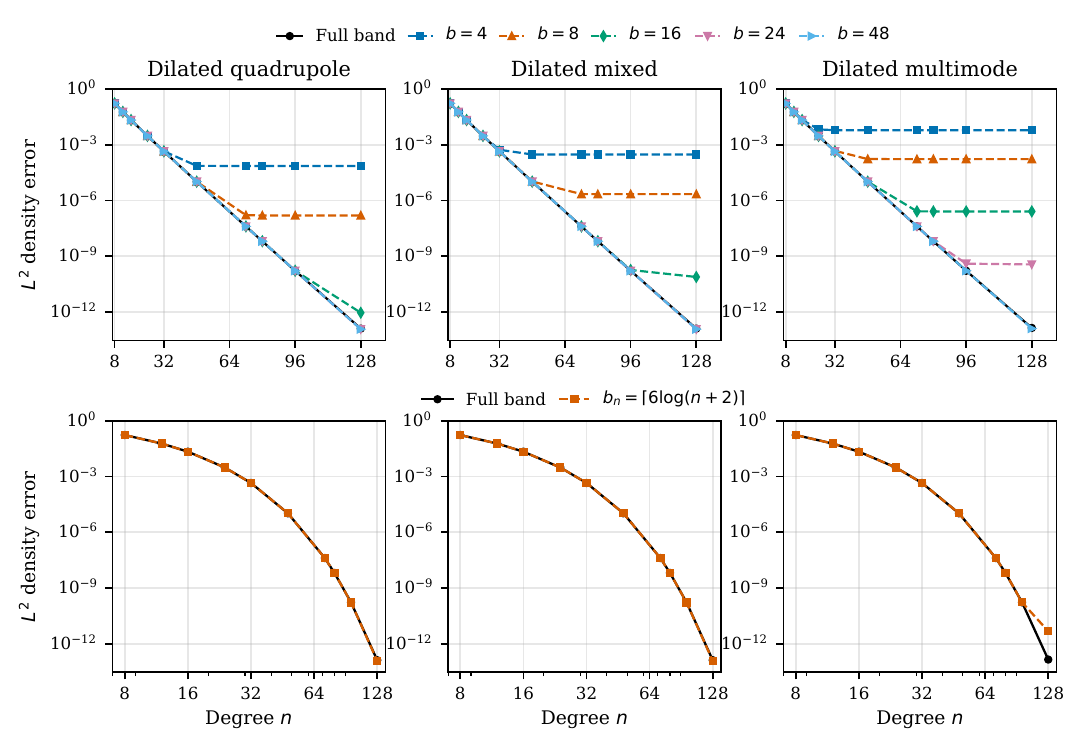}
\caption{$L^2$ density errors for fixed bandwidths (top) and for the preset bandwidth \eqref{eq:logrule} (bottom).}
\label{fig:manufactured-convergence}
\end{figure}

We test $n=8,12,16,24,32,48,72,80,96,128$ using the full band $b=2n$
and fixed bands $b=4,8,16,24,48$ (capped at $2n$).
To evaluate a bandwidth rule that requires no a priori knowledge of the full-band error,
we also prescribe
\begin{equation}\label{eq:logrule}
b_n=\min\{2n,\lceil 6\log(n+2)\rceil\}
\end{equation}
in advance. Figure~\ref{fig:manufactured-convergence} reports the resulting $L^2$ density errors.
While fixed narrow bands produce error floors as $n$ increases, the preset rule~\eqref{eq:logrule} tracks the full-band accuracy closely across all tested degrees on the quadrupole and mixed surfaces. On the more oscillatory multimode surface, $b_{128}=30$ yields an error of $4.68\times10^{-12}$, compared with $1.39\times10^{-13}$ for the full band.
This slight discrepancy reflects the higher angular frequency content of $r_{\mathrm{multi}}$, which narrows the complex analyticity neighborhood $\epsilon$ in Lemma \ref{lem:uniform-rotation-estimates} and thereby reduces the exponential decay rate $c$ in Theorem \ref{thm:main}, requiring a slightly larger logarithmic prefactor $L_t \ge (t+1)/c$ (e.g., $b=34$; see Table~1) to recover full-band accuracy.

\subsection{Bandwidth, computational cost, and storage}
We compare the full band with the smallest integer bandwidth
\(
 b_*(n)=\min\{0\le b\le2n:E_{L^2}(n,b)<2E_{L^2}(n,2n)\}.
\)
This is an a posteriori measure of compression at the full-band accuracy,
using the known density to set the error threshold.
It differs from the preset logarithmic rule \eqref{eq:logrule}, which uses neither the full-band error nor the exact density in selecting the bandwidth.
Bandwidths are searched in increasing integer order. The selected band is then assembled independently to measure its matrix-generation cost.

All systems are solved from zero by restarted GMRES with restart $40$ and relative residual tolerance $10^{-14}$.
Timings were obtained in MATLAB R2024a on an Intel Core i7-9750H with $16$ GB of memory, using six threads.
Matrix-generation times consist of source transforms~\eqref{eq:global-source-moments} and retained-entry assembly~\eqref{eq:streamed-entry}.
Source and assembly times are recorded separately for each full-band and compressed run.
Table~\ref{tab:three-surface-solve} reports the resulting costs and errors.
\begin{table}[htbp]
\centering
\scriptsize
\setlength{\tabcolsep}{3pt}
\caption{Matrix-generation and solve times for the manufactured density, with retained rates and $L^2$ errors. Matrix-generation times are source transforms \eqref{eq:global-source-moments} plus entrywise assembly \eqref{eq:streamed-entry}.}
\label{tab:three-surface-solve}
\begin{tabular}{lcccccc}
\toprule
Surface & $n$ & $b$ & \shortstack{Retained\\rate} & \shortstack{Matrix generation (s)\\(source + assembly)} & \shortstack{Linear solve\\(s)} & $E_{L^2}$ \\
\midrule
\multirow[c]{10}{*}[\dimexpr-2\aboverulesep-2\belowrulesep-2\cmidrulewidth\relax]{\shortstack[l]{Dilated\\quadrupole}} & \multirow[c]{2}{*}{48} & 6 & 6.004\% & $8.571\,(7.477+1.094)$ & $0.028$ & $1.10\times10^{-5}$ \\
 &  & 96 & 100.000\% & $14.392\,(6.522+7.870)$ & $0.306$ & $1.04\times10^{-5}$ \\
\cmidrule(lr){2-7}
 & \multirow[c]{2}{*}{72} & 10 & 6.957\% & $31.570\,(21.992+9.578)$ & $0.135$ & $4.13\times10^{-8}$ \\
 &  & 144 & 100.000\% & $105.326\,(19.188+86.138)$ & $1.536$ & $4.06\times10^{-8}$ \\
\cmidrule(lr){2-7}
 & \multirow[c]{2}{*}{80} & 10 & 5.752\% & $40.989\,(27.341+13.648)$ & $0.138$ & $9.86\times10^{-9}$ \\
 &  & 160 & 100.000\% & $199.945\,(28.823+171.122)$ & $3.534$ & $6.47\times10^{-9}$ \\
\cmidrule(lr){2-7}
 & \multirow[c]{2}{*}{96} & 14 & 7.460\% & $86.354\,(45.115+41.239)$ & $0.392$ & $1.68\times10^{-10}$ \\
 &  & 192 & 100.000\% & $764.116\,(65.227+698.889)$ & $5.907$ & $1.67\times10^{-10}$ \\
\cmidrule(lr){2-7}
 & \multirow[c]{2}{*}{128} & 18 & 6.918\% & $514.851\,(172.892+341.959)$ & $1.303$ & $1.28\times10^{-13}$ \\
 &  & 256 & 100.000\% & $5271.813\,(216.772+5055.041)$ & $25.493$ & $1.29\times10^{-13}$ \\
\midrule
\multirow[c]{10}{*}[\dimexpr-2\aboverulesep-2\belowrulesep-2\cmidrulewidth\relax]{\shortstack[l]{Dilated\\mixed}} & \multirow[c]{2}{*}{48} & 7 & 7.791\% & $9.834\,(8.427+1.407)$ & $0.038$ & $1.26\times10^{-5}$ \\
 &  & 96 & 100.000\% & $29.715\,(12.811+16.904)$ & $0.368$ & $1.04\times10^{-5}$ \\
\cmidrule(lr){2-7}
 & \multirow[c]{2}{*}{72} & 11 & 8.203\% & $36.000\,(23.682+12.318)$ & $0.178$ & $6.17\times10^{-8}$ \\
 &  & 144 & 100.000\% & $194.210\,(32.883+161.327)$ & $2.149$ & $4.06\times10^{-8}$ \\
\cmidrule(lr){2-7}
 & \multirow[c]{2}{*}{80} & 12 & 7.903\% & $52.112\,(31.195+20.917)$ & $0.243$ & $1.23\times10^{-8}$ \\
 &  & 160 & 100.000\% & $384.372\,(51.543+332.830)$ & $3.446$ & $6.47\times10^{-9}$ \\
\cmidrule(lr){2-7}
 & \multirow[c]{2}{*}{96} & 15 & 8.414\% & $114.120\,(56.002+58.117)$ & $0.518$ & $2.98\times10^{-10}$ \\
 &  & 192 & 100.000\% & $961.497\,(81.212+880.284)$ & $8.598$ & $1.67\times10^{-10}$ \\
\cmidrule(lr){2-7}
 & \multirow[c]{2}{*}{128} & 21 & 9.074\% & $455.710\,(126.010+329.700)$ & $1.787$ & $1.84\times10^{-13}$ \\
 &  & 256 & 100.000\% & $4771.267\,(189.453+4581.814)$ & $20.733$ & $1.29\times10^{-13}$ \\
\midrule
\multirow[c]{10}{*}[\dimexpr-2\aboverulesep-2\belowrulesep-2\cmidrulewidth\relax]{\shortstack[l]{Dilated\\multimode}} & \multirow[c]{2}{*}{48} & 11 & 16.489\% & $22.188\,(20.208+1.981)$ & $0.066$ & $1.76\times10^{-5}$ \\
 &  & 96 & 100.000\% & $60.663\,(41.214+19.449)$ & $0.330$ & $1.04\times10^{-5}$ \\
\cmidrule(lr){2-7}
 & \multirow[c]{2}{*}{72} & 18 & 18.752\% & $81.896\,(60.732+21.163)$ & $0.408$ & $6.53\times10^{-8}$ \\
 &  & 144 & 100.000\% & $225.294\,(87.951+137.343)$ & $1.813$ & $4.06\times10^{-8}$ \\
\cmidrule(lr){2-7}
 & \multirow[c]{2}{*}{80} & 20 & 18.709\% & $141.169\,(92.343+48.827)$ & $0.638$ & $1.15\times10^{-8}$ \\
 &  & 160 & 100.000\% & $318.493\,(100.426+218.067)$ & $2.957$ & $6.47\times10^{-9}$ \\
\cmidrule(lr){2-7}
 & \multirow[c]{2}{*}{96} & 25 & 19.924\% & $255.036\,(139.029+116.007)$ & $1.205$ & $2.42\times10^{-10}$ \\
 &  & 192 & 100.000\% & $1126.207\,(230.272+895.935)$ & $6.520$ & $1.67\times10^{-10}$ \\
\cmidrule(lr){2-7}
 & \multirow[c]{2}{*}{128} & 34 & 20.495\% & $1809.670\,(551.907+1257.763)$ & $6.376$ & $2.74\times10^{-13}$ \\
 &  & 256 & 100.000\% & $4563.930\,(435.412+4128.518)$ & $30.605$ & $1.39\times10^{-13}$ \\
\bottomrule
\end{tabular}
\end{table}
At $n=128$, the selected bandwidths $18$, $21$, and $34$ retain $6.9\%$, $9.1\%$, and $20.5\%$ of the entries, respectively. These differences illustrate the geometry dependence of practical compression under the same accuracy criterion. GMRES takes $12$--$13$ iterations in the reported comparisons. Matrix generation dominates the solve.
For all three surfaces, the compressed system at $n=96$ is faster to assemble and solve than the full system at $n=80$, with density errors smaller by factors of approximately $22$--$39$.
The storage savings also become relevant at higher resolutions. For example, at $n=192$ ($M=37{,}249$), the full matrix alone would require approximately $22.2\,\mathrm{GB}$ in complex double precision, exceeding the $16\,\mathrm{GB}$ RAM of our test machine.

\section{Concluding remarks}
\label{sec:conclusion}

Fourier--Galerkin matrix compression for boundary integral equations on parametrized curves was introduced in \cite{CaiXu2008} and later extended to other equations and geometries; see, for example, \cite{FangJiangSu2025,JiangXu2010}. Here we consider the corresponding spherical-harmonic
Galerkin method for double-layer equations on real-analytic radial surfaces. We prove exponential decay of the matrix entries away from the joint
degree--order diagonal by resolving the directional singularity of the kernel and studying its rotational regularity on $\mathrm{SO}(3)$. A logarithmic bandwidth reduces the storage requirement to $\mathcal O(M\log^2 M)$ without losing Galerkin stability or any prescribed algebraic convergence order.
For matrix assembly, we use local angular truncation and partial rotations that can be reused along each latitude.  With $\mathcal O(n)$ nodes in the polar variable and each outer coordinate, logarithmic cutoffs and bandwidths give an assembly cost of $\mathcal O(M^2\log^2 M)$ operations while keeping the additional angular approximation error of any prescribed algebraic order.

A natural next step is to establish the quadrature error bounds assumed in Corollary~\ref{cor:fully-discrete} by studying the interplay between quadrature resolution, matrix compression, and local angular truncation. Relevant results include those on spectral boundary integral methods and singular quadrature \cite{GimbutasVeerapaneni2013,GrahamSloan2002}, quasi--Monte Carlo rules and QMC designs on the sphere \cite{BrauchartDick2012,BrauchartSaffSloanWomersley2014}, Marcinkiewicz--Zygmund inequalities on spheres and manifolds \cite{FilbirMhaskar2011,MhaskarNarcowichWard2001}, spherical quadrature for second-kind integral equations \cite{AnWu2026}, and the stability of quadrature-based Galerkin schemes \cite{Wu2026AML}.

\bibliographystyle{siamplain}
\bibliography{references}
 
\end{document}